\documentclass[11pt,reqno]{amsart}
\usepackage{amsmath, amssymb, graphicx, mathrsfs, hyperref}

\usepackage{cleveref}

\usepackage{amsthm}
\usepackage{palatino}
\usepackage{autonum}
\usepackage[makeroom]{cancel}
\usepackage{enumitem}  
\usepackage[usenames,dvipsnames,svgnames]{xcolor}
\usepackage[top=1in, bottom=1in, left=1in, right=1in]{geometry} 

\renewcommand{\min}{\operatorname{min}}
\newcommand{\s}{{\sigma}}

\renewcommand{\s}{\mathbf{s}}

\newcommand{\F}{{\mathbb{F}}}

\renewcommand{\pmod}[1]{\,(\textup{mod}\,#1)}
\theoremstyle{plain}
\newtheorem{theorem}{Theorem}[section]
\newtheorem{lemma}[theorem]{Lemma}
\newtheorem{corollary}[theorem]{Corollary}

\newtheorem{proposition}[theorem]{Proposition}
\newtheorem{definition}[theorem]{Definition}

\newtheorem*{remark*}{Remark}
\newtheorem{example}[theorem]{Example}

\usepackage{import}
\usepackage{xifthen}
\usepackage{pdfpages}
\usepackage{mathtools}

\numberwithin{equation}{section}
\usepackage{enumitem, hyperref}
\makeatletter
\def\namedlabel#1#2{\begingroup
	#2%
	\def\@currentlabel{#2}%
	\phantomsection\label{#1}\endgroup
}
\makeatother

\usepackage{hyperref} 
\definecolor{labelkey}{rgb}{1,0,0}

\begin{document}

\title[MZVs over global function fields]{Vanishing of multiple zeta values over global function fields}
	
\author[Jagannath Sahoo]{Jagannath Sahoo} 

\address{Department of Mathematics,  Indraprastha Institute of Information Technology Delhi, New Delhi, India, 110020.} 

\email{jagannath.sahoo@alumni.iitgn.ac.in, jagannaths@iiitd.ac.in}

\author[Biswanath Samanta]{Biswanath Samanta}

\address{Department of Mathematical Sciences, Indian Institute of Science Education and Research Mohali, SAS Nagar, Punjab - 140306, India } \email{biswa.uoh@gmail.com}
	

\begin{abstract}
In this article, we study the vanishing and non-vanishing of multiple zeta values (MZVs) over global function fields. 
Let $C$ be a smooth, projective, geometrically connected curve over a finite field $\mathbb{F}_q$, with a $\mathbb{F}_q$-rational point $\infty$.
When $q=p$ is a prime, we prove that the MZVs at negative integers vanish only at what we call ``trivial zeros'', whenever $C$ has at least two $\mathbb{F}_p$-rational points. 
We also prove that for an arbitrary prime power $q$, MZVs at positive integers are non-zero whenever the successive differences of the Weierstrass non-gap sequence associated to $\infty$ are non-increasing.
\end{abstract}

\maketitle

\section{Introduction}

Let $\F_q$ be the finite field with $q$ elements, where $q$ is power of a prime $p$. Let $C$ be smooth, projective, geometrically connected curve defined over \(\mathbb{F}_q\), with an $\F_q$ rational point $\infty$.
Let $K/\F_q(t)$ be the function field of $C$ over $\F_q$. Let $A := H^0(C \setminus \{\infty\}, \mathcal{O}_C)$ the ring of regular functions away from \(\infty\). Throught the article, we fix a sign function \(\mathrm{sgn} \colon K^\times \to \F_q^\times,\) that is, a group homomorphism whose restriction to $\F_q^\times$ is the identity map. An element $a\in A\setminus\{0\}$ is called monic if $\mathrm{sgn}(a)=1$.
Let $A_+$ denote  the set of monics in $A$,  $A_{n+}$ denote the monics in $A$ of degree $n$, and
$K_\infty$  denote the completion of $K$ at $\infty$.
The Carlitz zeta values $\zeta(k)$ are defined for positive integers $k$ as
$$
\zeta{(k)} = \sum_{a \in A_+} \frac{1}{a^k} \in K_\infty,
$$
which was introduced by 
Carlitz \cite{Carl} for $A= \F_q[T]$  and was extended to negative integers by Goss \cite{Goss79}.
Later, Thakur \cite{Tha04} extended this theory to multiple zeta values as defined below.  We refer to the survey article by Thakur \cite{Tha17} for more details.


\begin{definition}
    For an integer $s$ and a non-negative integer $n$, we define the power sums
    \begin{align}\label{def on S}
        S_n(s):= \sum_{a \in A_{n^+}} \frac{1}{a^s}.
    \end{align}
\end{definition}

\begin{definition}
For $\mathbf{s} =(s_1, \dots, s_r), \, s_i \in \mathbb{Z}$, define multiple zeta value
   \begin{align}\label{definition of mzv}
   \zeta(s_1, s_2, \cdots, s_r)
   =
   \sum_{n_1> n_2> \cdots > n_r\geq 0} S_{n_1}(s_1)S_{n_2}(s_2)\cdots S_{n_r}(s_r) \in K_\infty.
   \end{align}
\end{definition}

Several aspects of MZVs over function fields, such as their non-vanishing, zero distribution, and transcendence have been studied extensively. In \cite{Thakur}, Thakur established the non-vanishing of MZVs over $\mathbb{F}_q[t]$ at positive integers by studying the valuations of the associated power sums, using a result of Sheats \cite{Sheats}. The non-vanishing result of Thakur plays an important role in the study of transcendence properties of MZVs (see \cite{Cha14}). The study of non-vanishing of MZVs has also been extended to function fields associated with curves of higher genus. More recently, Matsuzuki \cite{Mat} generalized the non-vanishing result of Thakur to function fields associated with curves satisfying certain conditions on their Weierstrass non-gap sequences.

The vanishing of MZVs over $\mathbb{F}_q[t]$ at negative integers for the case $r=1$ was studied by Goss \cite{Goss79}. In the case $r>1$, Shi \cite{Shi22} completely characterized the zeros of MZVs over $\mathbb{F}_q[t]$ at negative integers and showed that they vanish only at trivial zeros. Subsequently, Shen \cite{Shen} studied the vanishing of interpolated $v$-adic MZVs at negative integers and established a similar result when $v$ is a finite place of degree one.

In this article, we study the vanishing and non-vanishing of MZVs over global function fields at negative and positive integers. In the negative integer case, we generalize the result of Shi \cite{Shi22} to global function fields over $\mathbb{F}_p$. In the positive integer case, we extend the result of Matsuzuki \cite{Mat} to  curves for which the successive differences of the Weierstrass non-gap sequence associated with a $\F_p$-rational point are non-increasing.

\subsection{Notation}
Unless otherwise stated, let $C$ be a smooth, projective, geometrically connected curve over $\F_p$ with an $\F_p$-rational point $\infty$.
For an integer \(i \geq 0\), let
\[L(i\infty)
    := \{f \in \kappa(C): div(f)+i\infty \geq 0\} \cup \{0\} \]
be the Riemann--Roch space corresponding to the divisor $i\infty$. Thus \(L(i\infty)\) consists of rational functions on \(C\) having no poles outside \(\infty\) and having pole at \(\infty\) of order at most \(i\).

\begin{definition}
The \emph{non-gap sequence} of $C$ associated with \(\infty\) is the strictly increasing sequence
\[
0=d_0<d_1<d_2<\cdots
\]
of non-negative integers characterized by the condition
\[
\dim_{\mathbb{F}_q}L(i\infty)-\dim_{\mathbb{F}_q}L((i-1)\infty)
=
\begin{cases}
1 & \text{if } i=d_j \text{ for some } j,\\
0 & \text{otherwise}.
\end{cases}
\]
Equivalently, the integers \(d_j\) are precisely the pole orders that occur for functions in \(A\) at the point \(\infty\).
\end{definition}

\begin{example}\label{exam:non-gap sequence}
By the Riemann--Roch theorem, we have the following basic examples.
\begin{enumerate}
    \item If \(C=\mathbb{P}^1\), then   $d_j=j  \text{ for all } j\geq 0.$
    
    \item If $C=E$ is an elliptic curve, then  $d_0=0,  d_j=j+1 \text{ for all } j\geq 1.$

    \item By Weierstrass gap theorem, we have $d_i=g+i$ for all $i\geq g$, where $g$ is the genus of $C$. In particular, the successive gaps $d_{i+1}-d_i$ are equal to $1$ for all $i\geq g$.
\end{enumerate}
\end{example}

For each $i\geq 0$, choose a monic element $\xi_i \in L(d_i\infty)\setminus L((d_i-1)\infty),$ that is, an element of whose order of pole at $\infty$ is exactly $d_i$. Then $\{\xi_0=1,\xi_1,\dots,\xi_i\}$ forms an $\mathbb{F}_q\)-basis of $L(d_i \infty)$. Consequently, every monic element $\eta$ of degree $d_i$ admits a unique expression of the form $\eta = f_0\xi_0+\cdots+f_{i-1}\xi_{i-1}+\xi_i$, where \(f_0,\dots,f_{i-1}\in\mathbb{F}_q\).

\begin{definition}
Let \(p\) be a prime. For \(k\in \mathbb{N}\), let \(\ell_p(k)\) denote the sum of the digits of \(k\) in base \(p\). Define
\[
L_k:=\frac{\ell_p(k)}{p-1}.
\]
Note that \(k\equiv \ell_p(k)\pmod{p-1}.\) Hence \(L_k\) is an integer if and only if \((p-1)\mid k\). In this case, we say that \(k\) is \emph{\(p\)-even}.
\end{definition}

\subsection{MZVs at negative integers}


For $\mathbf{s}=(s_1, s_2, \dots, s_n) \in \mathbb{Z}^r$ with each $s_j<0$, there could be two types of zeros of \(\zeta(\mathbf{s})\). We will prove in \Cref{thm:S_n non zero} that if \(s_j<0\) then \(S_d(s_j)=0\) for sufficiently large \(d\). Therefore, under certain condition on $\mathbf{s}$, every summand in the defining expression of \(\zeta(\mathbf{s})\) vanishes individually. Following \cite{Shen} and \cite{Shi22}, we want to call such zeros as trivial zeros, whereas all remaining zeros are called nontrivial zeros. This leads us to the following definition.

\begin{definition}\label{def:trivial zeros}
  An element $(s_1, s_2, \dots,s_r) \in \mathbb{Z}^r$, with each $s_j \in \mathbb{Z}_{<0}$ is called a trivial zero   for $\zeta$ if there exist $1 \leq j \leq r-1$ such that $r-j > L_{-s_j}$. Any other zero is called a nontrivial zero.
\end{definition}

We will show that every trivial zero, as defined above, is actually zero of $\zeta({\mathbf{s}})$ in Corollary~\ref{trivial zeros are actually zero}.

When $C=\mathbb{P}^1$ over $\F_q$, by \cite{Goss79}, \cite{Thakur}, and \cite{Shi22} we have a complete classification of the vanishing of $\zeta(\mathbf{s})$ for MZVs over $\mathbb{F}_q(t)$ when all entries of $\mathbf{s}$ have the same sign. More precisely, for $K=\mathbb{F}_q(t)$ and $\mathbf{s}=(s_1,\dots,s_r)\in\mathbb{Z}^r$ with all $s_i$ having the same sign, $\zeta(\mathbf{s})=0$ if and only if either $r=1$, $s_1<0$ and $s_1$ is $q$-even, or $r>1$ and $\mathbf{s}$ is a trivial zero.

These results for $\mathbb{F}_q(t)$ motivate the question of whether a similar characterization holds for general function fields. Our main theorem gives an positive answer when $q=p$ is a prime and the underlying curve has at least two $\mathbb{F}_p$-rational points.

\begin{theorem}\label{main thoerem_1}
Let $q=p$ be a prime and $K/\F_p(t)$ be a function field of a curve with atleast two $\F_p$-rational point. Let $r > 1$ and $\mathbf{s} = (s_1, s_2, \dots, s_r) \in \mathbb{Z}^r$ with each $s_i< 0$. Then $\zeta(\s)=0$ if and only if $\mathbf{s}$ is a trivial zero.
\end{theorem}

By the Hasse--Weil bound, the assumption is satisfied for every curve of genus $g$ over $\F_p$ whenever $p -1 \ge 2g\sqrt{p}$. For example this is true for all elliptic curves over $\F_p$ for prime $p \ge 5$. As a consequence of the above theorem together with \cite{Mat}, we have a complete classification for vanishing of $\zeta(\mathbf{s})$ associated to any elliptic curve over $\F_p$ with $p \ge 5$, when all entries of $\mathbf{s}$ have the same sign.

\begin{corollary}
    Let $p \ge 5$ be a prime and $K/\F_p(t)$ be the function field of an elliptic curve over $\F_p$. Let $\mathbf{s}=(s_1, \dots, s_r) \in \mathbb{Z}^r$ with all $s_i$ having the same sign. Then $\zeta(\mathbf{s})=0$ if and only if $\mathbf{s}$ is a trivial zero.
\end{corollary}
\subsection{MZVs at positive integers}
Let $C/\F_q$ be a smooth, projective, geometrically connected curve with an $\mathbb{F}_q$-rational point $\infty$. Let $ \{0=d_0< d_1< d_2<\cdots \}$ be the corresponding non-gap sequence. Define
$\Delta_j:=d_j-d_{j-1}$ for $(j\geq 1)$. 
By Weierstrass gap theorem, it is known that $d_j = g+j$ for all $j \geq g$ and hence 
$\Delta_j= 1$ 
for all 
$j \geq g+1$.
Assume that $\Delta_1 \geq \Delta_2 \geq \dots \geq \Delta_{g+1}=1$. Under this assumption, we state our non-vanishing theorem below.

\begin{theorem}\label{main theorem_2}
Let $C/\F_q$ be a smooth projective geometrically connected curve over $\F_q$ with an $\mathbb{F}_q$-rational point $\infty$ and $ \{0=d_0< d_1< d_2<\cdots \}$ be the corresponding non-gap sequence. Assume that $\Delta_1 \geq \Delta_2 \geq \dots \geq \Delta_{g+1}=1$, where $\Delta_j:=d_j-d_{j-1}$ for $j\geq 1$.
 Then, for every positive integer $r$, we have
$\zeta(s_1, s_2, \cdots, s_r) \neq 0$ for any 
$(s_1, s_2, \cdots, s_r) \in \mathbb{N}^r$.
\end{theorem}

Our theorem extends the theorem of Matsuzuki \cite[Theorem 1.2]{Mat}. Our result also applies to curves beyond those considered in \cite{Mat} as shown in the following example.

\begin{example}\label{example}
Let $C$ be the algebraic curve given by the homogeneous equation 
$ F(X,Y,Z) = X^3Y + Y^3Z + Z^3X = 0$
in 
$\mathbb{P}^2_{\F_5}$.
Then $C$ is a smooth projective geometrically connected curve over $\mathbb{F}_q$
of genus $3$. Furthermore, 
$P = [0:1:0]$ 
is an $\F_5$-rational point on $C$, and the corresponding Weierstrass non-gap sequence is 
$\{0, 3, 5, 6, 7, \cdots\}$.    In this example, we have 
$\Delta_1=3, \Delta_2=2, \Delta_3= 1, \Delta_4=1, \cdots,$ 
which satisfies the condition of our theorem but outside the cases considered in \cite{Mat}.
 \end{example}

 As a consequence of \Cref{main theorem_2} together with \Cref{main thoerem_1}, we have a complete classification of vanishing of $\zeta(\mathbf{s})$, when all entries of $\mathbf{s}$ have the same sign.

\begin{corollary}
    Let $K/\F_p(t)$ be the function field of a curve $C$ of genus $g$ over $\F_p$ with an $\F_p$-rational point $\infty$. Let $\{d_0, d_1, \cdots)$ be the non-gap sequence associated with $\infty$, satisfying the following conditions:
    
    \begin{enumerate}
        \item $p-1 \ge 2g\sqrt{p}$;
        \item $\Delta_1 \geq \Delta_2 \geq \dots \geq \Delta_{g+1}=1$, where $\Delta_j:=d_j-d_{j-1}$ for $j\geq 1$.
    \end{enumerate}
    Let $\mathbf{s}=(s_1, \dots, s_r) \in \mathbb{Z}^r$ with all $s_i$ having the same sign. Then $\zeta(\mathbf{s})=0$ if and only if $\mathbf{s}$ is a trivial zero.
\end{corollary}

\section{Multiple Zeta Values at Negative Integer}\label{sec:negative integers}
The goal of this section is to prove \Cref{main thoerem_1},
which states that MZVs at negative integers vanish only at
trivial zeros. Throughout this
section, we assume that the field of constants is $\F_p$ and $C/\F_p$ is a nice curve with $|C(\F_p)| \geq 2$. We begin by recording the following two standard results without proof for ease of reference.

\begin{lemma}
Let $\F_p$ be the finite field with $q$ is a power of a prime $p$.
\begin{enumerate}
\item Fundamental identity in finite fields;
\begin{equation}
\sum_{f \in \F_q} f^k =
\begin{cases}
 -1 \qquad k \geq 1 \text{ and } (q-1) \mid k\\
 0 \qquad (k=0) \text{ or } (k \geq 1 \text{ and } (q-1) \nmid k).
\end{cases}
\end{equation}

\item  Multinomial coeffiecients, $\binom{-s}{m_0, \dots , m_d}$ is zero in $\F_p$ if and only if the sum $-s = m_0 +\dots + m_i$ has carry over base $p$.
\end{enumerate}
\end{lemma}

\begin{proof}
Proof follows from the fact that $\F_q^{\times}$ is cyclic. Second follows from Lucas's theorem for multinomial coefficients. 
\end{proof}

As a first step toward understanding \(\zeta(s_1, s_2, \cdots, s_r)\) at negative integers, we analyze  the  \(S_{d_n}(s)\) for \(s<0\). Expanding \eqref{def on S} by using multinomial expansion, we obtain 
\begin{align}
S_{d_n}(s)
&= \sum_{a \in A_{d_n}^+} \frac{1}{a^s}\\
&=\sum_{f_0,\dots,f_{n-1}\in \F_p}
\bigl(\xi_n+f_{n-1}\xi_{n-1}+ \cdots f_0\xi_0\bigr)^{-s}\\
&=\sum_{f_0,\dots,f_{n-1}\in \F_p} \sum_{\substack{m_0+\cdots+m_n=-s \\ m_j\geq 0}}
\binom{-s}{m_0,\dots,m_n}
(\xi_n)^{m_0} (f_{n-1}\xi_{n-1})^{m_{1}} \cdots (f_0\xi_0)^{m_n}\\
&= \sum_{f_0,\dots,f_{n-1}\in \F_p} \sum_{\substack{
m_0+\cdots+m_n=-s \\
m_0\geq 0,\,
(p-1)\mid m_j>0,\,
1\leq j\leq n
}}
\binom{-s}{m_0,\dots,m_n}
\, \left( f_{n-1}^{m_1} f_{n-2}^{m_2} \cdots f_0^{m_n}\right) \left(  \xi_n^{m_0}\xi_{n-1}^{m_1} \cdots \xi_0^{m_n} \right)\\
&= (-1)^n \sum_{\substack{
m_0 \oplus \cdots \oplus m_n=-s \\
m_0\geq 0,\,
(p-1)\mid m_n>0,\,
1\leq i\leq i
}}
\binom{-s}{m_0,\dots,m_i}
\, \left(  \xi_n^{m_0}\xi_{n-1}^{m_1} \cdots \xi_0^{m_n} \right).
\end{align}
So, we have
\begin{equation}\label{expression of Sdn}
S_{d_n}(s)= (-1)^n \sum_{(m_j)_{j=0}^n \in U_n(-s)} \, \binom{-s}{m_0,\dots,m_n} \left(  \xi_n^{m_0}\xi_{n-1}^{m_1} \cdots \xi_0^{m_n} \right),
\end{equation}
where $U_n(-s)$ consists of all $(n+1)$-tuples satisfying
\begin{equation}\label{carry free decomposition}
  \begin{cases}
    -s = m_0 \oplus m_1 \oplus \cdots \oplus m_n, \\
    m_0 \ge 0, \\
    m_j > 0 \text{ and } (p-1) \mid m_j, \quad 1 \le j \le n.
  \end{cases}
\end{equation}

\noindent Here $\oplus$ means addition with no carry over base $p$. Thus, every coefficient appearing in \cref{expression of Sdn} belongs to $\mathbb{F}_p^\times$ and is therefore a unit with respect to every finite-place valuation.

\subsection{Digit multisets of a number}\label{digit multisets}
For $s \in \mathbb{Z}_{<0}$ write, 
$$-s = \sum_{i \ge 0} \alpha_ip^i, \quad 0 \le \alpha_i \le p-1.$$

Let $\mathcal{P}(-s)$ be the multiset containing $\alpha_i$ copies of $p^i$ for all $i \ge 0$. 
Then $|\mathcal{P}(-s)|= \ell_p(-s)$, where $\ell_p(-s)$ is the sum of the base-$p$ digits of $-s > 0$. A carry-free decomposition in \cref{carry free decomposition} is exactly a partition of the multiset $\mathcal{P}(-s)$ into submultisets 
\begin{equation}\label{equivalent of carry free decomposition}
    \mathcal{P}(-s)  = \mathcal{P}(m_0) \sqcup \dots \sqcup \mathcal{P}(m_n).
\end{equation}
Since $p^i \equiv 1 \pmod{p-1}$ for all $i \ge 0$, we have $m \equiv \ell_p(m) \pmod{p-1}$. Therefore we have
\begin{equation}\label{m and p(m)}
m \equiv |\mathcal{P}(m)| \pmod{p-1}.
\end{equation}

Let $B = \lfloor L_{-s} \rfloor$. Then  
\begin{equation}\label{notation B h rho}
\ell_p(-s) = B(p-1) + \rho, \quad 0 \leq \rho < p-1.
\end{equation}

The following lemma provides a convenient criterion to determine when $U_n(-s)$ is non-empty. Although the result follows from \cite{Shen}, its proof there relies on a result of \cite{Sheats}. We provide a direct proof here, with the aim of making the argument more accessible and transparent.

\begin{lemma}[Non-emptiness criterion] \label{lem:non empty criterion}
For $s \in \mathbb{Z}<0$ we have $U_n(-s) \neq \emptyset$ if and only if $n \le \lfloor L_{-s} \rfloor$.
\end{lemma}

\begin{proof}
Let $(m_0, \dots, m_n) \in U_n(-s)$. By defintion of $U_n(-s)$, for $1 \le j \le n$, each $m_j$ are positive and multiples of $p-1$. By \cref{m and p(m)}, $| \mathcal{P}(m_j)| \equiv m_j \pmod{p-1}$ and therefore $|\mathcal{P}(m_j)|$ are positive multiple of $p-1$. By \cref{equivalent of carry free decomposition}, $ n(p-1) \le |\mathcal{P}(-s)|=\ell_p(-s)= \lfloor L_{-s} \rfloor (p-1)+ \rho$. Hence, we conclude $n \le \lfloor L_{-s} \rfloor$.

For the converse, let $n \leq \lfloor L_{-s} \rfloor$. By definition,
this is equivalent to
\[
n(p-1) \leq \ell_p(-s) = |\mathcal{P}(-s)|.
\]
We can therefore partition $n(p-1)$ elements of $\mathcal{P}(-s)$
into $n$ disjoint groups, each containing exactly $p-1$ elements.
Let $m_1,m_2,\dots,m_n$ be the sums of the elements in these groups,
and let $m_0$ be the sum of the remaining elements. By
\Cref{m and p(m)}, we have $ m_j \equiv |\mathcal{P}(m_j)| = p-1 \equiv 0 \pmod{p-1}$ for each $j=1,\ldots,n$. Thus, each $m_j$ is a positive multiple of $p-1$, while $m_0 \geq 0$. Hence, $(m_0,m_1,\ldots,m_n) \in U_n(-s).$
\end{proof}

By assumption on $C/\F_p$ we have $| C(\F_p)| \ge 2$. Let $P \in C(\mathbb{F}_p)\setminus \{\infty\}$ and $v_P : K^\times \to \mathbb{Z}$ denote the corresponding valuation. To study the vanishing of MZVs, we will use a suitable basis of
$A$ with respect to the valuation $v_P$. The following lemma shows that such a basis can be chosen with pairwise distinct valuations.

\begin{lemma}\label{lem:v_P-basis}
There exists a basis $\{\xi_0=1, \xi_1, \xi_2, \dots\}$ of $A$ consisting of monic elements $\xi_i \in L(d_i\infty) \setminus L((d_i-1)\infty)$ such that
the integers $e_i := v_P(\xi_i)$ satisfy $e_0 = 0$ and $e_1, e_2, \dots$ are positive and pairwise distinct.
\end{lemma}

\begin{proof}
As $C/\F_p$ is a smooth curve and $P \in C(\F_p)$, the local ring $\mathcal{O}_{C,P}$ is a DVR. Let $\pi$ be a uniformizer. For any finite-dimensional $\mathbb{F}_p$-subspace $W \subset A$, we consdier it's $\pi$-adic filtration $\{W_m\}_{m \ge 0}$ where $W_m := \{ f \in W : v_P(f) \ge m \}$. Since $P \in C(\mathbb{F}_p)$, its residue field is $\kappa(P) = \mathbb{F}_p$. The map $W_m \to \mathcal{O}_{C, P}$ defined by $f \mapsto f/\pi^m$ induces a well-define $\mathbb{F}_p$-linear injection $W_{m} / W_{m+1} \hookrightarrow \kappa(P) = \mathbb{F}_p,$ so 
\begin{align}
    \dim_{\mathbb{F}_p}(W_{m}/W_{m+1}) =\begin{cases} 1 \quad \text{ if } m \in v_P(W \setminus \{0\})\\
     0 \quad  \text{otherwise.} 
    \end{cases}
\end{align}

Summing over all $m \ge 0$, we get  $\vert{}v_P(W \setminus \{0\})\vert{} = \dim_{\mathbb{F}_p}(W).$

\vspace{0.4em}

Let us apply this to the $\F_p$-subspace $W_i:=L(d_i\infty)$ and let $V_i := v_P(W_i \setminus \{0\}) \subset \mathbb{Z}_{\ge 0}$. As $\dim_{\F_p}L(d_i\infty)= i+1$, we get  $\vert{}V_i\vert{} = \vert{}V_{i-1}\vert{} + 1$ and $V_{i-1} \subsetneq V_i$ for every $i \ge 1$. Hence there is a unique sequence of integer $e_i$ such that $V_i \setminus V_{i-1} = \{e_i\}$. Since $W_0 = \mathbb{F}_p$, we have $V_0 = \{0\}$ and $e_0 = 0$, and therefore $e_1, e_2, \dots \in \mathbb{Z}_{>0}$ are pairwise distinct. For each $i \ge 1$, choose $f_i \in W_i$ with $v_P(f_i) = e_i$. Since $e_i \notin V_{i-1}$, we have $f_i \notin W_{i-1}$, so $f_i$ has exact pole order $d_i$ at $\infty$. Divide $f_i$ by $sgn(f_i) \in \mathbb{F}_p^\times$ to get  a monic element $\xi_i \in L(d_i\infty) \setminus L((d_i-1)\infty)$ with $v_P(\xi_i) = e_i$.
\end{proof}

We fix the basis $\{\xi_i\}_{i \ge 0}$ of $A$ coming from Lemma~\ref{lem:v_P-basis} for the rest of the section. For $ s< 0$, recall the expansion
\begin{equation}
S_{d_n}(s)= (-1)^n \sum_{(m_j)_{j=0}^n \in U_n(-s)} \, \binom{-s}{m_0,\dots,m_n} \left(  \xi_n^{m_0}\xi_{n-1}^{m_1} \cdots \xi_0^{m_n} \right).
\end{equation}

As the multinomial coefficients in the expression are nonzero in $\mathbb{F}_p$, they have $v_P$-valuation $0$. Thus the $v_P$-valuation of the summand indexed by $(m_0, \dots, m_n) \in U_n(-s)$ is
given by the 
$$W_n(m_0, \dots, m_n) := m_0 e_n + m_1 e_{n-1} + \cdots + m_{n-1} e_1 \in \mathbb{Z}_{\ge 0}.$$

We now aim to compute the $v_P$-valuation of $S_{d_n}(s)$. Since a finite valuation implies that $S_{d_n}(s)$ is non-zero, it is enough to identify the summand of least $v_P$-valuation in the above expression. By the ultrametric triangle inequality, if this summand is unique, then the valuation of the sum equals
the valuation of this summand. Our next theorem establishes this uniqueness.

\begin{lemma}[Unique least-valuation term]\label{lem:unique-min}
Let $s< 0$, let $B = \lfloor L_{-s} \rfloor$, and fix $1 \le n \le B$. Then $W_n$ attains a unique minimum on $U_n(-s)$. 
\end{lemma}

\begin{proof}
Let $\mathcal{P}(-s)$ denote the multiset of $p$ powers whose sum is $-s$. Then following section~\ref{digit multisets}, we have $| \mathcal{P}(-s)| = \ell_p(-s)$ and 
$$\ell_p(-s)=B(p-1)+ \rho, \quad 0 \le \rho <p-1.$$

For $(m_0, \dots, m_n) \in U_n(-s)$,  by divisibility condition $(p-1) \mid m_j$, we have $(p-1) \mid b_j$ where $b_j:=\ell_p(m_j)$ for all $1 \le j \le n$. Given a minimizer $(m_0, \dots, m_n) \in U_n(-s)$ of $W_n$, we first determine $b_j$, which is the sum of the digit of $m_j$ in its p-adic expansion. If $b_j \ge 2(p-1)$ for some $1 \le j \le n-1$, moving any $p-1$ elements from $\mathcal{P}(m_j)$ to $\mathcal{P}(m_n)$, 
we get a new element $(m_j^{\prime})_j$ of $U_n(-s)$ such that $$W_n(m_0^{\prime}, \dots, m_n^{\prime})- W_n(m_0, \dots, m_n)= (m_j^{\prime}-m_j)e_{n-j} < 0. $$

Similarly, since $b_0 \equiv l_p(-s) \equiv \rho \pmod h$, if $b_0 \ge \rho + (p-1)$, moving $p-1$
elements from $\mathcal{P}(m_0)$ to $\mathcal{P}(m_n)$ strictly decreases $W_n$. Hence every minimizer $(m_0, m_1, \dots, m_n) \in U_n(-s)$ satisfies
$$b_0 = \rho, \qquad b_1 = \cdots = b_{n-1} = p-1, \qquad b_n = (B - n + 1)(p-1).$$

Now suppose that two coordinates $m_i$ and $m_j$ ($0 \le i,j \le n$) have weights $e_{n-i} > e_{n-j}$ and contain powers $p^\alpha \in \mathcal{P}(m_i)$ and $p^\beta \in \mathcal{P}(m_j)$ with $\alpha > \beta$. If we exchange $p^\alpha$ and $p^\beta$, carry-freeness and the digit counts $b_i$ and $b_j$ remain unchanged. However, the value of $W_n$ decreases by
$$
(e_{n-i}-e_{n-j})(p^\alpha-p^\beta)>0.
$$
Thus, in any minimizer, the smaller powers of $p$ must be assigned to the coordinates with larger weights. In particular, the smallest prime power in $\mathcal{P}(-s)$ must be assigned to the coordinate with the largest weight, the next smallest to the coordinate with the second largest weight, and so on. As by Lemma~\ref{lem:v_P-basis}, $e_0,e_1,\ldots,e_n$ are pairwise distinct, this determines the tuple $(m_0,\dots,m_n)$ uniquely.
\end{proof}

As a consequence, we get the following theorem, together with Lemma~\ref{lem:non empty criterion}, provides a criterion for
check whether $S_{d_n}(s)$ vanishes, without need to compute it explicitly.

\begin{theorem}\label{thm:S_n non zero}
	For $s \in \mathbb{Z}_{<0}$, $S_{d_n}(s) \neq 0$ if and only $n\le \lfloor L_{-s} \rfloor$.
\end{theorem}

\begin{proof}
If $S_{d_n}(s) \neq 0$, then the sum in \eqref{expression of Sdn} is nonempty, which implies $U_n(-s) \neq \emptyset$. Hence, by Lemma \ref{lem:non empty criterion}, we have 
$n\le \lfloor L_{-s} \rfloor$.
Conversely, if $n\le \lfloor L_{-s} \rfloor$, then by Lemma \ref{lem:unique-min} there is a unique summand in \eqref{expression of Sdn} of least $v_P$-valuation. By the ultrametric triangle inequality, $v_P(S_{d_n}(-s))= v_P(\xi_n^{m_0} \xi_{n-1}^{m_1} \dots \xi_0^{m_n})=W_n(m_0, \dots, m_n)$ is a finite number and hence, $S_{d_n}(s) \ne 0$.
\end{proof}

As a corollary to the above, we obtain a sufficient condition for vanishing of the MZVs. We show that the MZVs corresponding to trivial zeros (as defined in Def.~\ref{def:trivial zeros}) are indeed zero.

\begin{corollary}\label{trivial zeros are actually zero}
     Let $r>1$ and $(s_1, s_2, \dots s_r) \in \mathbb{Z}^r$
    with each
    $s_i < 0$. If there exists
    $1 \leq i \leq r-1$ 
    such that
    $r-i >L_{-s_i}$,
    then 
\[
\zeta(s_1, s_2, \cdots, s_r)
   :=
   \sum_{n_1> n_2> \cdots > n_r\geq 0} S_{n_1}(s_1)S_{n_2}(s_2)\cdots S_{n_r}(s_r)=0.
\]
\end{corollary}

\begin{proof}
For each $n_1> n_2> \cdots > n_r\geq 0$, let $n_1=d_{f(1)}> n_2=d_{f(2)}> \dots > n_r=d_{f(r)}$. As non-gap sequence is a strictly increasing sequence, we have $f(1)> \dots > f(r)\geq 0$. So, $f(i) \geq r-i$ for all $i$. 
By given hypothesis, there exists
$1 \leq i \leq r-1$ 
such that 
$f(i) \geq r-i > L_{-s_i}$
then by Theorem \ref{thm:S_n non zero}, we have 
$S_{n_i}(s_i)= S_{d_{f{(i)}}}(s_i)=0$. 
Hence,
$S_{n_1}(s_1)S_{n_2}(s_2)\cdots S_{n_r}(s_r) =0$, which implies $\zeta(s_1, s_2, \dots, s_r)=0$.
\end{proof}


\begin{theorem}\label{thm:strict monotone}
    For $s<0$, let 
    $\mathbf{v}_n(s):= v_P(S_{d_n}(s)) \in \mathbb{Z} \cup \{+ \infty\}$
    and 
    $B:= \lfloor L_{-s} \rfloor$.
    Then, we have
    \begin{align}
        0= \mathbf{v}_0(s) \leq \mathbf{v}_1(s) < \mathbf{v}_2(s)< \cdots < \mathbf{v}_{B+1}(s) = +\infty.
    \end{align}
Moreover, $\mathbf{v}_1(s)=0$ if and only if $(p-1) \mid (-s)$.
\end{theorem}

\begin{proof}

Since $S_{d_0}(s) = 1$, we have $\mathbf{v}_0(s) = 0$, while by Lemma \ref{lem:non empty criterion} and \Cref{thm:S_n non zero},  we have $S_{d_{B+1}}(s) = 0$
which gives $\mathbf{v}_{B+1}(s) = +\infty$. For $n = 1$, Lemma \ref{lem:v_P-basis}
gives $$\mathbf{v}_1(s) = \min_{(m_0, m_1) \in U_1(k)} m_0 e_1 \ge 0,$$ with equality
if and only if $m_0 = 0$, i.e., $(p-1) \mid (-s)$. 

Now fix $2 \le n \le B$. From Lemma \ref{lem:unique-min}, let $(m_0, m_1, \cdots, m_n) \in U_n(-s)$ be the unique tuple which minimizes $W_n$. Then, 
\begin{align}
    \mathbf{v}_n(s)= v_P(S_{d_n}(s))= v_P\left(  \xi_n^{m_0}\xi_{n-1}^{m_1} \cdots \xi_0^{m_n} \right)=  W_n(m_0, \dots, m_n).
\end{align}

Let $\ell_p= B(p-1) + \rho$ with $0 \leq  \rho < p-1$. Since, $(p-1)| m_1$ and $m_1 >0,$ we have 
$\ell_p \geq p-1$. 
Now, write
$m_1 = m_{11} \oplus m_{12}$ such that $\ell_p(m_{11})=\rho$, which implies that 
$\ell_p(m_{12})=\ell_p(m_1)-\rho \geq 1$.
Let 
$(m_0', \cdots, m_{n-1}')=(m_{11}, m_2, \cdots,m_{n-1}, m_n+m_0+m_{12})$. 
By construction, 
$m_0', \cdots, m_{n-1}'$ is a partition of $-s$ with no carry over base $p$. 
To show 
$(m_0', \cdots, m_{n-1}') \in U_{n-1}(-s)$, it is enough to prove that 
$(p-1) | m_n+ m_0+m_{12}$.
Since 
$(p-1) | m_i$ for all $1 \leq i \leq n$, we have 
$m_0 \equiv -s \pmod{p-1}$.
On the other hand, 
$-s \equiv \ell_p(-s) \equiv \rho \pmod{p-1}$, 
which implies 
$m_0 \equiv \rho \pmod{p-1}$.
Also, the partition of $m_1$ implies that $m_{12} \equiv -\rho \pmod{p-1}$, which proves that $m_n+ m_0+m_{12} \equiv 0 \pmod{p-1}$.
Now, we have
\begin{align}
    &W_n(m_0, m_1, \cdots, m_n) - W_{n-1}(m_0', \cdots, m_{n-1}')
    \\
    &=(m_0e_n + m_1 e_{n-1}+ \cdots + m_{n-1}e_1) - (m_0' e_{n-1} + m_1' e_{n-2}+ \cdots + m_{n-2}' e_1)
    \\
    &=(m_0e_n + m_1 e_{n-1}+ \cdots + m_{n-1}e_1) - (m_{11} e_{n-1} + m_2 e_{n-2}+ \cdots + m_{n-1} e_1)
    \\
    &= m_0 e_n + (m_1-m_{11})e_{n-1} > 0,
\end{align}
Hence, we have
\begin{align}
    \mathbf{v}_{n-1}(s)
    = \min_{\mathbf{m}\in U_{n-1}(s)}W_{n-1}(\mathbf{m}) 
    \leq W_{n-1}(m_0', \cdots, m_{n-1}')
    < W_n(m_0, m_1, \cdots, m_n) 
    = \mathbf{v}_n(s).
\end{align}
\end{proof}

We are now in a position to prove our main theorem of the article.
\begin{proof}[Proof of Theorem~\ref{main thoerem_1}]
If $\mathbf{s}$ is a trivial zero, by Corollary \ref{trivial zeros are actually zero} we have $\zeta(\mathbf{s})=0$. For the converse, 
we show that if $\mathbf{s}:= (s_1, s_2, \cdots, s_r)$ is not a trivial zero then 
\[
\zeta(\mathbf{s})
   :=
   \sum_{n_1> n_2> \cdots > n_r\geq 0} S_{n_1}(s_1)S_{n_2}(s_2)\cdots S_{n_r}(s_r) \neq 0
\]
If $\mathbf{s}$ is not a trivial zero, then 
$r-i \le L_{-s_i}$ for all $1 \le i \le r.$ 
Then by \Cref{thm:S_n non zero}, $S_{d_{r-i}}(s_i) \neq 0$ 
for all $1 \le i \le r$. 
Therefore, the term 
$T_0:=S_{d_{r-1}}(s_1) S_{d_{r-2}}(s_2) \dots S_{d_{0}}(s_r) \neq 0$ 
and 
\begin{align}
    v_P(T_0)
    = 
    \sum_{i=1}^{r}v_P(S_{d_{r-i}}(s_i)).
\end{align}
We claim that for any other term $T=S_{n_1}(s_1)S_{n_2}(s_2)\cdots S_{n_r}(s_r)$, we have $v_P(T) > v_P(T_0)$, which makes $T_0$ a unique summand with smallest $v_P$-valuation. For any such term $T$, we have 
$n_i \ge d_{r - i}$ for all $1 \le i \le r$, and there exists at least one
 index $j \le r-1$ with $n_j > d_{r - j} \ge d_1$. 
 By Theorem~\ref{thm:strict monotone}, we deduce 
 $\mathbf{v}_{n_i}(s_i) \ge \mathbf{v}_{r-i}(s_i)$ 
 for
 all $i$ and strict inequality 
 $\mathbf{v}_{n_j}(s_j) > \mathbf{v}_{r-j}(s_j)$ at $j$.
 Hence, we have
 $$v_P(T) = \sum_{i=1}^r \nu_{n_i}(s_i) > \sum_{i=1}^r \nu_{r-i}(s_i) = v_P(T_0).$$
By strict triangle inequality of valuation, $v_P(\zeta(s)= v_P(T_0)$, which implies that 
$\zeta(\mathbf{s}) \neq 0$.
\end{proof}

\section{Non vanishing of Multiple Zeta Values at positive Integer}\label{sec:positive integers}

In \cite{Mat}, it was shown that if $C/\mathbb{F}_q$ is a smooth, projective, geometrically connected curve with an $\mathbb{F}_q$-rational point $\infty$ satisfying one of two particular non-gap sequences, then the multiple zeta value $\zeta(s_1,\dots,s_r)$ is non-zero for every $(s_1,\dots,s_r)\in\mathbb{N}^r$. In this section, we generalize their argument to curves whose non-gap sequence $(d_n)_{n\geq 0}$ has non-increasing successive gaps. These curves include the projective line $\mathbb{P}^1$, elliptic curves and all the curves considered in \cite{Mat}. Moreover, it contains curves beyond those considered in \cite{Mat}, as shown in Example~\ref{example}. 

Throught this section by a `nice' curve we mean a smooth, projective, geometrically connected curve over $\F_q$. Let $K/\F_q(t)$ be the corresponding function field over $\F_q$. As done in Section \ref{sec:negative integers}, to study the non-vanishing of $\zeta(s_1, s_2, \cdots, s_r)$ at positive integers, we first analyze the power sum $S_{d_n}(s)$ for $s>0$.
We first recall a sequence of positive integers that plays an important role in evaluating the valuations $v_{\infty}(S_d(s))$ fo the power sums. We refer to \cite[Example 2.10]{Mat} for an worked-out example of this sequence.

\begin{definition}\cite[Def. 2.9.]{Mat}
Let $q$ be a prime power of a prime $p$. For a positive integer $s$, we recursively define the following sequence of natural number $\{G_i\}_{i \geq 0}$, which depends only on $q$ and $s$ (but not on
the choice of curve $C$).
For each $i\geq 0$, the number $G_i$ is the smallest positive multiple of
$q-1$ such that the summation
\[
(s-1)+G_0+G_1+\cdots+G_{i-1}+G_i
\]
has no carry over base $p$.
\end{definition}

\begin{definition}
  For a nice curve $C/\mathbb{F}_q$ of genus $g$, with an $\mathbb{F}_q$ rational point $\infty$, let $\{d_i\}_{i \geq 0}$ be the associated non-gap sequence. For positive integers $m_0,\ldots,m_{i-1}$, define the weighted sum as follows: $$WS_C(m_0, \dots, m_{i-1})=\sum_{j=0}^{i-1}(d_i-d_j)m_j.$$  
\end{definition}

We now recall a combinatorial result due to Sheats, which has been played a key role in the proof of the non-vanishing of MZVs (see \cite{Thakur, Mat}). We state a version of this result given in \cite{Mat}.

\begin{lemma}\cite[Lemma 2.11.]{Mat}\label{lem:sheats lem}
Suppose that the tuple $(m_0, \dots, m_{i-1})$ of positive integers satisfies the following three conditions:
\begin{enumerate}
    \item Each of $m_0,\dots, m_{i-1}$ is a multiple of $q - 1$;
    \item The sum $(s - 1) + m_0 + ··· + m_{i-1}$ has no carry over base $p$;
    \item  $(m_0, \dots, m_{i-1}) \neq (G_0,\dots, G_{i-1}).$
    \end{enumerate}
Then we have $WS_{\mathbb{P}_1} (G_0, ..., G_{i-1}) < WS_{\mathbb{P}_1} (m_0, ..., m_{i-1}).$
\end{lemma}

In other words, Lemma \ref{lem:sheats lem} says that among all the tuples satisfying conditions (1) and (2), 
$(G_0,\dots, G_{i-1})$ uniquely minimizes the weighted sum associated with the projective line $\mathbb{P}_1$. To prove our main theorem of this section (which is \Cref{main theorem_2}), our goal is to  show that under suitable assumption on the non-gap sequence, $(G_0,\dots, G_{i-1})$  uniquely minimizes the weighted sum associated to the curve.

\begin{lemma}\label{lem:gen sheats lem for C}
Let $C/\F_q$ be a nice curve, with an $\mathbb{F}_q$ rational point $\infty$. Suppose that the tuple 
$(m_0,\ldots,m_{i-1})$
of positive integers satisfies the following
conditions:
\begin{enumerate}
    \item Each $m_j$ is a positive multiple of $q-1$;
    \item The sum $(s-1)+m_0+\cdots+m_{i-1}$ has no carry over base $p$;
    \item $(m_0,\ldots,m_{i-1})\neq (G_0,\ldots,G_{i-1}).$
\end{enumerate}
Then, we have
$
    WS_C(G_0, \dots , G_{i-1}) < WS_C(m_0, \dots, m_{i-1}).
$
\end{lemma}

\begin{proof}
For each  $0\leq h\leq i-1$, the partial sum
$        (s-1)+m_0+\cdots+m_h
$ 
has no carry over base $p$, since the full sum $(s-1)+m_0+\cdots+m_{i-1}$ has no carry over base $p$. By Lemma~\ref{lem:sheats lem}, we have

\begin{align}\label{ineq for P1}
    WS_{\mathbb{P}^1}(G_0, \dots , G_{h}) \leq WS_{\mathbb{P}^1}(m_0, \dots, m_{h}),
\end{align}
for all 
$0\leq h\leq i-1$.
 Define
$
        \lambda_h:=\Delta_{h+1}-\Delta_{h+2}
        \quad (0\leq h\leq i-2), \text{ and } \lambda_{i-1}:=\Delta_i .
$
By the monotonicity assumption on $\{\Delta_j\}$, we have $\lambda_h\geq 0,$ for all $0\leq h\leq i-1$. We claim that, for any  tuple 
$(x_0,\ldots,x_{i-1})$, one can write
\begin{align}
        WS_C(x_0,\ldots,x_{i-1})
        =
        \sum_{h=0}^{i-1}
        \lambda_h
        WS_{\mathbb P^1}(x_0,\ldots,x_h). \label{wt sum C}
\end{align}
 The coefficient of \(x_j\) on the right-hand side of
\eqref{wt sum C} is
\begin{align}
    \sum_{h=j}^{i-1}\lambda_h(h+1-j) &=
        \sum_{h=j}^{i-2}
        (\Delta_{h+1}-\Delta_{h+2})(h+1-j)
        +\Delta_i(i-j)  \\
        &=
        \Delta_{j+1}+\Delta_{j+2}+\cdots+\Delta_i  \\
        &=
        d_i-d_j,
\end{align}
 Hence, the identity \eqref{wt sum C} follows.
Further, using \eqref{wt sum C}, we have
\begin{align}\label{diff for C}
        WS_C(m_0,\ldots,m_{i-1})-WS_C(G_0,\ldots,G_{i-1})
        &=
        \sum_{h=0}^{i-1}
        \lambda_h
        \left\{
        WS_{\mathbb P^1}(m_0,\ldots,m_h)
        -
        WS_{\mathbb P^1}(G_0,\ldots,G_h)
        \right\}.
\end{align}
Note that each summand on the right hand side above is non-negative by \eqref{ineq for P1} and since 
$\lambda_h \geq 0$.
Since 
$ (m_0,\ldots,m_{i-1})\neq (G_0,\ldots,G_{i-1})$, by Lemma \ref{lem:sheats lem}, we have
$$   WS_{\mathbb{P}^1}(G_0, \dots , G_{i-1}) < WS_{\mathbb{P}^1}(m_0, \dots, m_{i-1}).
$$

Combining this with the fact that,
$\lambda_{i-1}=\Delta_i >0$ and from \eqref{diff for C}, we conclude that
\begin{align}
WS_C(m_0,\ldots,m_{i-1})-WS_C(G_0,\ldots,G_{i-1})>0.
\end{align}
\end{proof}

The following result determines the $\infty$-adic valuations of the power sums 
$S_{d_i}(s)$. As in Matsuzuki's argument \cite[Prop. 3.1]{Mat}, the valuation of a power sum is determined by the unique term with minimum valuation in its multinomial expansion.
\begin{proposition}\label{prop:inf val power sum}
    Let \(C\) be a nice curve over \(\mathbb{F}_q\) of genus $g$, with an $\mathbb{F}_q$ rational point $\infty$ and $ \{0=d_0< d_1< d_2<\cdots \}$ be the corresponding non-gap sequence. 
 Assume that $\Delta_1 \geq \Delta_2 \geq \dots \geq \Delta_{g+1}=1$, where $\Delta_r:=d_r-d_{r-1}$ for $r\geq 1$. Then, for any positive integer $s$, we have
 \begin{align}
     v_\infty(S_{d_i}(s))= d_i s+ WS_C(G_0,\dots, G_{i-1}).
 \end{align}
\end{proposition}

\begin{proof}
The proof follows the same line of arguments as in \cite[Proposition 3.1]{Mat}. The only modification is in identifying the unique term of smallest $v_{\infty}$-valuation, where we apply Lemma \ref{lem:gen sheats lem for C} instead of Lemma \ref{lem:sheats lem}.
\end{proof}

\begin{proof}[Proof of  Theorem ~\ref{main theorem_2}]
By Proposition \ref{prop:inf val power sum}, for every positive integer $s$ and every $ i \geq 1$, we have
\begin{align}\label{strict inc of val}
    v_\infty(S_{d_{i-1}}(s))- v_\infty(S_{d_{i}}(s))
    = (d_{i-1}-d_i)(s+G_0+\cdots+G_{i-1})<0.
\end{align}
Thus, for each fixed positive integer $s$, the sequence of valuations 
$\{v_\infty(S_{d_{i}}(s))\}_{i \geq 0}$ is strictly increasing.
Now, by the definition of multiple zeta values, we have
\begin{align}
  \zeta(s_1,\ldots,s_r)
=
\sum_{i_1>\cdots>i_r\geq 0}
S_{d_{i_1}}(s_1)\cdots S_{d_{i_r}}(s_r).  
\end{align}
We claim that the summand 
$S_{d_{r-1}}(s_1)S_{d_{r-2}}(s_2)\cdots S_{d_0}(s_r)$
is the unique term with least valuation.
Since $i_1>\cdots>i_r\geq 0$, 
for any other summand
$S_{d_{i_1}}(s_1)\cdots S_{d_{i_r}}(s_r)$,
we have 
$d_{r-j} \leq d_{i_j}$
for all
$1 \leq j \leq r$ 
with strict inequality for atleast one $j$.
Hence by \eqref{strict inc of val}, 
we obtain 
\begin{align}
    v_\infty\left(
S_{d_{i_1}}(s_1)\cdots S_{d_{i_r}}(s_r)
\right)
> 
v_\infty\left(
S_{d_{r-1}}(s_1)S_{d_{r-2}}(s_2)
\cdots S_{d_0}(s_r)
\right),
\end{align}
for any
$(d_{i_1}, \cdots, d_{i_r}) \neq (d_{r-1}, \cdots, d_0)$.
Thus by strict triangle inequality of valuation
$$
\begin{aligned}
v_\infty\left(\zeta(s_1,\ldots,s_r)\right)
=
v_\infty\left(
S_{d_{r-1}}(s_1)S_{d_{r-2}}(s_2)
\cdots S_{d_0}(s_r)
\right) <\infty.
\end{aligned}
$$
Therefore, \(\zeta(s_1,\ldots,s_r)\neq 0\), completing the proof of Theorem~\ref{main theorem_2}.
\end{proof}


\section*{Acknowledgment}
J. Sahoo would like to thank UM-DAE CEBS, Mumbai and IIIT Delhi, where parts of this work were carried out. J. Sahoo also gratefully acknowledges the financial support received through the research project of Prof. Sneha Chaubey (Project No. CRG/2023/001743).
B. Samanta was partially supported by an Institute Postdoctoral Fellowship from the Indian Institute of Science Education and Research (IISER) Mohali.




\begin{thebibliography}{99}

\bibitem[Car35]{Carl}L. Carlitz, On certain functions connected with polynomials in a Galois field, Duke Math. J. {\bf 1} (1935), no.~2, 137--168.

\bibitem[Cha14]{Cha14}C.-Y. Chang, Linear independence of monomials of multizeta values in positive characteristic, Compos. Math. {\bf 150} (2014), no.~11, 1789--1808;


\bibitem[Ful89]{fulton} W. Fulton, \textit{Algebraic Curves: An Introduction to Algebraic Geometry}, 
Advanced Book Classics, Addison-Wesley, 1989.


\bibitem[Goss79]{Goss79}
D.~M. Goss, $v$-adic zeta functions, $L$-series and measures for function fields, Invent. Math. {\bf 55} (1979), no.~2, 107--119.


\bibitem[She98]{Sheats} J. Sheats, The Riemann hypothesis for the Goss zeta function for $\mathbb{F}_q[t]$, J. Number Theory {\bf 71}(1) (1998) 121--157.




\bibitem[Shen22]{Shen} Q. Shen, Zero distribution of v-adic multiple zeta values over $\mathbb{F}_q(t)$, International Journal of Number Theory, {\bf 18}(01), 131-139, 2022.


\bibitem[Sti09]{stichtenoth} H. Stichtenoth, \textit{Algebraic Function Fields and Codes}, 
Graduate Texts in Mathematics \textbf{254}, Springer-Verlag Berlin Heidelberg, 2nd Edition, 2009.

\bibitem[Shi22]{Shi22}S. Shi, Vanishing of multizeta values over $\Bbb F_q[t]$ at negative integers, Canad. Math. Bull. {\bf 65} (2022), no.~1, 9--29.

\bibitem[Tha04]{Tha04}
D.~S. Thakur, {\it Function field arithmetic}, World Sci. Publ., River Edge, NJ, 2004.

\bibitem[Tha09]{Thakur} D.~S. Thakur, Power sums with applications to multiple zeta and zeta zero distribution for $F_q[t]$, Finite Fields Appl. {\bf 15} (2009) 534–552.


\bibitem[Tha17]{Tha17} D.~S. Thakur, Multizeta values for function fields: a survey, J. Th\'eor. Nombres Bordeaux {\bf 29} (2017), no.~3, 997--1023;


\bibitem[Mat24]{Mat} D. Matsuzuki, Non-vanishing of multiple zeta values for higher genus curves over finite fields. Journal of Number Theory 262 (2024): 607-617.





\end{thebibliography}

\end{document}